\RequirePackage{fix-cm}
\documentclass[aop,preprint]{imsart}
\RequirePackage{amsthm,amsmath,amsfonts,amssymb}
\RequirePackage[numbers,sort&compress]{natbib}
\RequirePackage[hidelinks,unicode]{hyperref}
\startlocaldefs
\numberwithin{equation}{section}
\theoremstyle{plain}
\newtheorem{theorem}{Theorem}[section]
\newtheorem{corollary}[theorem]{Corollary}
\newtheorem{lemma}{Lemma}[section]
\newcommand{\Z}{\mathbb Z}

\newcommand{\PP}{\mathbb P}
\newcommand{\EE}{\mathbb E}
\newcommand{\ind}{\mathbf{1}}
\newcommand{\pc}{p_{\mathrm c}}

\newcommand{\norm}[1]{\lVert#1\rVert_\infty}
\endlocaldefs

\hypersetup{
	colorlinks=true,
	linkcolor=blue,
	filecolor=magenta,
	urlcolor=blue,
	citecolor=blue,
	pdfstartview=FitH,
	breaklinks=true
}

\begin{document}
\begin{frontmatter}
\hypersetup{pdftitle={A finite test for Bernoulli percolation},
 pdfsubject={A finite-scale criterion for Bernoulli bond percolation},
 pdfkeywords={cluster size, percolation, critical probability, discrete torus}}
\title{A new proof for $\theta(p_c)=0$}
\runtitle{A new proof for $\theta(p_c)=0$}
\author{Wei Wu \thanks{Mathematics Department,	New York University Shanghai, 567 West Yangsi Road, Pudong, Shanghai
		Email: \textsf{wei.wu@nyu.edu}.} \and Shangjie Yang\thanks{Department of Applied Mathematics,    Fluminense Federal University, Niterói/RJ, 24210-201, Brasil.
		Email: \textsf{syang@id.uff.br}.}}
\date{}
\begin{abstract}
We present a new proof for continuity of Bernoulli bond percolation
on \(\Z^d\) for \(d\ge3\). 
\end{abstract}
\end{frontmatter}

\section{Introduction}\label{sec:test}
Consider nearest-neighbour Bernoulli bond percolation on \(\Z^d\), \(d\ge2\).
Under \(\PP_p\), each edge is open independently with probability
\(p\). Write \(C(v)\) for the open cluster of \(v\) and set
\[
    \theta(p)=\PP_p\bigl(|C(0)|=\infty\bigr),\qquad
    \pc=\inf\{p\in[0,1]:\theta(p)>0\}.
\]

A central question for the model introduced by Broadbent and
Hammersley~\citep{BH} is whether \(\theta(\pc)=0\).
On the square lattice, Harris~\citep{Har} proved that
\(\theta(1/2)=0\), and Kesten~\citep{Kes} identified \(\pc=1/2\).
Barsky and Aizenman~\citep{BA} deduced \(\theta(\pc)=0\) from the
triangle condition, which Hara and Slade~\citep{HS} proved for
sufficiently large \(d\) and Fitzner and van der Hofstad~\citep{FH}
for all \(d\ge11\). Grimmett and Marstrand~\citep{GM} showed that
slab critical probabilities converge to the full-lattice threshold.
Barsky, Grimmett and Newman~\citep{BGN} proved the absence of critical
percolation in half-spaces, and Duminil-Copin, Sidoravicius and
Tassion~\citep{DST} proved it in slabs.
Kozma and Nitzan~\citep{KN} reduced the full-lattice problem to a
connection inequality on finite graphs. A Lean proof of that
inequality~\citep{Led} settled the remaining dimensions
\(3\le d\le10\). 

We give a direct proof of \(\theta(\pc)=0\) by counting pairs of
boxes that meet distinct large clusters. This leads to a finite
criterion that is uniform in \(p\). For a nonempty finite rectangular
box \(K\subset\Z^d\), write
\[
    M_x=\max_{v\in K+x}|C(v)|,\qquad x\in\Z^d.
\]
Throughout the paper we take \(\delta=1/125\).

\begin{theorem}[A finite criterion for percolation]\label{thm:test}
Let \(d\ge3\). For every nonempty finite rectangular box
\(K\subset\Z^d\) there exists an integer \(N=N(d,K)\) such that,
for all \(p\in[0,1]\),
\begin{equation}\label{eq:test}
  \PP_p(M_0\ge N)\ge1-\delta/2
   \quad\Longrightarrow\quad
  \PP_p(M_0=\infty)\ge1-\delta .
\end{equation}
\end{theorem}

For each fixed \(p\), the probabilities \(\PP_p(M_0\ge N)\)
decrease to \(\PP_p(M_0=\infty)\) as \(N\to\infty\).
Theorem~\ref{thm:test} gives a single threshold \(N\) for which
\eqref{eq:test} holds simultaneously for all \(p\).

\begin{corollary}[Absence of percolation at criticality]\label{cor:pc}
For nearest-neighbour Bernoulli bond percolation on \(\Z^d\) with
\(d\ge3\), we have \(\theta(\pc)=0\).
\end{corollary}

\begin{proof}
Suppose that \(\theta(p)>0\). Changing finitely many edge states
cannot affect the existence of an infinite cluster. By Kolmogorov's
zero--one law, such a cluster therefore exists almost surely.
We may thus choose a finite box \(K\) large enough that
\[
    \PP_p(M_0=\infty)>1-\delta/2.
\]
Fix such a box and let \(N=N(d,K)\) be given by
Theorem~\ref{thm:test}. In particular,
\[
    \PP_p(M_0\ge N)>1-\delta/2.
\]

The event \(\{M_0\ge N\}\) depends on only finitely many edges.
Indeed, any cluster of size at least \(N\) meeting \(K\) contains
an open connected subgraph of \(N\) vertices meeting \(K\), obtained
by adding one vertex at a time. Such a subgraph lies within graph
distance \(N-1\) of \(K\). Consequently, the map
\(r\mapsto\PP_r(M_0\ge N)\) is a polynomial and hence continuous.

We may thus choose \(q<p\) such that
\(\PP_q(M_0\ge N)>1-\delta/2\). By \eqref{eq:test}, translation
invariance and the union bound,
\[
    1-\delta
    \le \PP_q(M_0=\infty)
    \le |K|\theta(q).
\]
It follows that \(\theta(q)>0\), and hence \(p>q\ge\pc\).
We conclude that \(\theta(\pc)=0\).
\end{proof}


\emph{Idea of the proof.}
Our aim is to bound the probability that \(7^j \le M_0<7^{j+1}\), for all sufficiently large $j$.
To this end, we count pairs of translates of \(K\) for which
this event occurs. For each such translate, choose a cluster
meeting it with between \(7^j\) and \(7^{j+1}-1\) vertices.
Pairs for which the chosen clusters coincide are controlled
deterministically, since a cluster of this size can meet at
most \(7^{j+1}|K|\) translates of \(K\).
Pairs for which the chosen clusters are distinct are controlled
probabilistically by the two finite-graph estimates proved in
Sections~\ref{sec:middle} and~\ref{sec:local}.

\section{Counting pairs of boxes}\label{sec:pairs}
Consider a finite graph with independent edge states.  Fix an integer \(n\ge1\)
and call an open cluster \emph{large} if it has at least \(n\) vertices.
For vertex sets \(A,B\), let \(D(A,B)\) be the event that there exist
distinct large clusters \(X,Y\) with \(X\cap A\ne\varnothing\) and
\(Y\cap B\ne\varnothing\). Write \(h(A,B)=\PP(D(A,B))\).
The sets \(A\) and \(B\) may overlap. In particular, \(h(B,B)\) is the
probability that \(B\) meets at least two distinct large clusters.

\begin{lemma}[Middle-box inequality]\label{lem:middle}
Let \(A,B,S\) be vertex sets. If \(S\) meets a large cluster with
probability at least \(1-\delta\), then
\begin{equation}\label{eq:middle}
       h(A,B)\le\tfrac54\bigl(h(A,S)+h(S,B)\bigr).
\end{equation}
\end{lemma}

\begin{lemma}[One-box estimate]\label{lem:local}
Consider Bernoulli bond percolation with a common edge parameter
\(p\) on the discrete torus \((\Z/L\Z)^d\). Suppose that translates
of a rectangular box \(B\) partition the vertex set. Let \(p_B\)
be the probability that every edge with both endpoints in \(B\)
is open. Then
\begin{equation}\label{eq:local}
                  p_B\, h(B,B)\le 2|B|/\sqrt n .
\end{equation}
\end{lemma}

\begin{proof}[Proof of Theorem~\ref{thm:test}]
Put \(u_j=\PP_p(M_0\ge7^j)\). We first bound \(u_j-u_{j+1}\)
for an arbitrary \(j\ge1\) such that \(u_j\ge1-\delta\).
Set \(n=7^j\) and let \(B=K+\{-1,0,1\}^d\) be the closed
\(\ell^\infty\)-neighbourhood of radius one of \(K\).

For this step we work on the torus \((\Z/L\Z)^d\) with edge
parameter \(p\). Choose \(L>\operatorname{diam}_\infty(K)+2\cdot7^{j+1}\)
divisible by each side length of \(B\) in vertices, so that
translates of \(B\) tile the torus. The graph-distance
\((7n-1)\)-neighbourhood of \(K\) then embeds in the torus as an
induced subgraph. By the locality argument in
Section~\ref{sec:test}, the probabilities of \(\{M_0\ge n\}\)
and \(\{M_0\ge7n\}\) on the torus equal \(u_j\) and \(u_{j+1}\),
respectively. We use this torus only to bound the difference
\(u_j-u_{j+1}\).

\emph{Different clusters.}
For integers \(r\ge1\), put
\(H(r)=\max_{x\in\Z^d:\,\norm{x}\le r}h(K,K+x)\),
with translates taken modulo \(L\). For \(\norm{x}\le2r\), take
\(S=K+y\) with \(y_i=\lfloor x_i/2\rfloor\). By translation
invariance, \(S\) meets a large cluster with probability
\(u_j\ge1-\delta\). Since both \(\norm{y}\) and \(\norm{x-y}\)
are at most \(r\), Lemma~\ref{lem:middle} gives
\[
      H(2r)\le\tfrac52H(r),\qquad
      H(2^j)\le(5/2)^jH(1).
\]
Since \(K\cup(K+x)\subseteq B\) whenever
\(\|x\|_\infty\le1\), we have
\[
    H(1)
    =\max_{\|x\|_\infty\le1}h(K,K+x)
    \le h(B,B).
\]
Since \(n\ge2\), the event \(\{M_0\ge n\}\) requires an open edge
with an endpoint in \(K\). A union bound gives
$
    1-\delta\le u_j\le2d|K|p.
$
Writing \(e(B)\) for the number of edges with both endpoints in
\(B\), we obtain
\[
    p_B=p^{e(B)}\ge
    \left(\frac{1-\delta}{2d|K|}\right)^{e(B)}>0.
\]
Lemma~\ref{lem:local} and the preceding bounds therefore give
\[
  H(1)\le h(B,B)\le C/\sqrt n,\qquad
  H(2^j)\le C\left(\frac{5}{2\sqrt7}\right)^j,\qquad
  C=2|B|\left(\frac{2d|K|}{1-\delta}\right)^{e(B)}.
\]

\emph{The same cluster.}
Let \(Q=\{0,\ldots,2^j-1\}^d\) and put
\[
    Z=\sum_{x\in Q}\ind_{\{n\le M_x<7n\}}.
\]
For each counted \(x\), choose a large cluster \(X_x\) meeting
\(K+x\). Since \(|X_x|<7n\), fewer than \(7n|K|\) indices \(y\in Q\)
can satisfy \((K+y)\cap X_x\ne\varnothing\). 
For any other counted \(y\), the clusters \(X_x\) and \(X_y\) are
distinct, so \(D(K+x,K+y)\) occurs. Counting ordered pairs,
including the diagonal, gives
\[
     Z^2\le 7n|K|Z+
                  \sum_{x,y\in Q}\ind_{D(K+x,K+y)} .
\]
Each event in the sum has probability at most \(H(2^j)\).
By translation invariance, \(\EE Z/|Q|=u_j-u_{j+1}\). Jensen's
inequality, \(Z\le |Q|\) and \(|Q|=2^{dj}\ge8^j\) give
\begin{equation}\label{eq:loss}
 (u_j-u_{j+1})^2\le \frac{\EE Z^2}{|Q|^2}
    \le \frac{7n|K|}{|Q|}+H(2^j)
    \le 7|K|\left(\frac78\right)^j+C\left(\frac5{2\sqrt7}\right)^j .
\end{equation}

\emph{Conclusion.}
Let \(b_j\) be the square root of the rightmost expression in
\eqref{eq:loss}, the
sequence \((b_j)\) is summable and depends only on \(d\) and \(K\).
Choose \(J\ge1\) such that
\(\sum_{j\ge J}b_j<\delta/2\), and set \(N=7^J\).

Suppose \(u_J\ge1-\delta/2\). We claim that for every \(k\ge J\),
\[
    u_k\ge u_J-\sum_{j=J}^{k-1}b_j
    \ge 1-\delta/2-\sum_{j\ge J}b_j
    >1-\delta.
\]
The claim holds for \(k=J\). The strict lower bound at \(k\)
allows us to apply \eqref{eq:loss} at \(j=k\), giving
\(u_{k+1}\ge u_k-b_k\) and completing the induction.
Letting \(k\to\infty\) yields \(\PP_p(M_0=\infty)\ge1-\delta\).
\end{proof}

\section{Proof of the middle-box lemma}\label{sec:middle}

Write \(D=D(A,B)\), and let \(V\) be the event that no large cluster
meets \(S\). We claim the following {\bf separation inequality}
\begin{equation}\label{eq:rare}
    \PP(D\cap V)\le \PP(V)^{1/3}\PP(D).
\end{equation}
To see that this implies the lemma, note that on \(D\setminus V\), any large cluster meeting \(S\) is
distinct from at least one of the two clusters witnessing \(D\).
Since \(\PP(V)\le\delta\), \eqref{eq:rare} yields
\[
    (1-\delta^{1/3})h(A,B)
    \le \PP(D\setminus V)
    \le h(A,S)+h(S,B).
\]
As \(\delta^{1/3}=1/5\), this proves \eqref{eq:middle}.

\emph{A weighted inequality.}
Opening one edge may merge the two clusters witnessing \(D\).
To keep track of each cluster separately, we prove a weighted
version of \eqref{eq:rare}. Assign a nonnegative weight \(w(X)\)
to each vertex set \(X\). Let \(\mathcal W\) be the collection of all ordered pairs
\((X,Y)\) of distinct large open clusters such that
\(X\cap A\ne\varnothing\) and \(Y\cap B\ne\varnothing\).
Define
\[
    J=\ind_V\max_{(X,Y)\in\mathcal W}w(X)w(Y),
    \qquad
    M=\max_{(X,Y)\in\mathcal W}\max\{w(X)^2,w(Y)^2\},
\]
with the convention that an empty maximum is zero.
We prove that
\[
    \EE J\le \PP(V)^{1/3} \,\EE M,
\]
for every choice of nonnegative weights \(w\). Taking \(w\equiv1\) recovers \eqref{eq:rare}.

\emph{The induction step.}
We prove the weighted inequality for every partial assignment of
edge states and every deterministic choice of weights, without any
restriction on \(\PP(V)\). Unexamined edges retain their independent
laws. We regard edges with opening probability zero or one as fixed
and induct on the number of unexamined edges.

If \(\PP(V)=0\), then \(J=0\) almost surely. If \(\PP(V)=1\), then
\(J\le M\) by \(ab\le\max\{a^2,b^2\}\) for \(a,b\ge0\).
These cases include the base case in which all edges are fixed.

Suppose now that \(0<\PP(V)<1\). Let \(R\) be the set of vertices
reachable from \(S\) by edges already fixed open, including \(S\)
itself. Some unexamined edge \(e\) must have an endpoint in \(R\),
since otherwise all clusters meeting \(S\) would be determined.
Choose such an edge using only the fixed edge states and let \(p\)
be its opening probability.

Keeping all other edge states unchanged, force \(e\) closed or open.
Write \(V_-\) and \(\mathcal W_-\) for the event \(V\) and the
collection \(\mathcal W\) in the closed configuration, and \(V_+\)
and \(\mathcal W_+\) for their counterparts in the open configuration.
Define
\[
    J_\pm=\ind_{V_\pm}
        \max_{(X,Y)\in\mathcal W_\pm}w(X)w(Y),
    \qquad
    M_\pm=\max_{(X,Y)\in\mathcal W_\pm}
        \max\{w(X)^2,w(Y)^2\}.
\]
Write
\[
    \alpha=\left(\frac{\PP(V_-)}{\PP(V)}\right)^{1/3},
    \qquad
    \beta=\left(\frac{\PP(V_+)}{\PP(V)}\right)^{1/3}.
\]
Since \(V_+\subseteq V_-\), we have
\(\alpha\ge1\ge\beta\ge0\). By the law of total probability,
\((1-p)\alpha^3+p\beta^3=1\), so \((1-p)\alpha\le1\).

In the closed configuration, the induction hypothesis gives
the factor \(\PP(V_-)^{1/3}\), which may exceed \(\PP(V)^{1/3}\).
To compensate, introduce the modified weights
\[
    w'(X)=
    \begin{cases}
        \alpha^{-1}w(X),
        & \text{if }X\text{ contains an endpoint of }e,\\
        w(X), & \text{otherwise}.
    \end{cases}
\]
Let \(J'_-\) and \(M'_-\) be defined as \(J_-\) and \(M_-\),
respectively, with \(w\) replaced by \(w'\).

Fix a realization of all edges other than \(e\). We compare the
quantities associated with the two possible states of \(e\) and
claim that
\begin{align}
    J_-&\le \alpha J'_--(\alpha-1)J_+,
        \label{eq:prod}\\
    \alpha^2M'_-&\le M_-+(\alpha^2-1)M_+.
        \label{eq:sq}
\end{align}

Outside \(V_-\), all three quantities in \eqref{eq:prod} vanish.
Suppose that \(V_-\) occurs.
By the choice of \(e\), one of its endpoints belongs to a cluster
meeting \(S\), which necessarily has fewer than \(n\) vertices.
Consequently, for every \((X,Y)\in\mathcal W_-\), at most one
of \(X\) and \(Y\) contains an endpoint of \(e\). Hence
\[
    w(X)w(Y)\le\alpha w'(X)w'(Y),
\]
and therefore \(J_-\le\alpha J'_-\).

If, in addition, \(V_+\) occurs, the open cluster containing \(e\)
meets \(S\) and has fewer than \(n\) vertices. Closing \(e\) thus
leaves all large clusters unchanged. In particular,
\(\mathcal W_-=\mathcal W_+\), and none of the clusters in these
pairs contains an endpoint of \(e\). It follows that
\[
    J_-=J'_-=J_+.
\]
This proves \eqref{eq:prod} on \(V_+\). On
\(V_-\setminus V_+\), the inequality follows from \(J_+=0\).

To prove \eqref{eq:sq}, consider either cluster \(X\) in a pair
belonging to \(\mathcal W_-\). If \(X\) contains an endpoint
of \(e\), then
\[
    \alpha^2w'(X)^2=w(X)^2\le M_-.
\]
Otherwise, opening \(e\) leaves \(X\) unchanged. Its partner
may grow but remains large and distinct from \(X\).
Consequently, \(X\) also belongs to a pair in \(\mathcal W_+\),
and hence
\[
    w(X)^2\le\min\{M_-,M_+\}.
\]
Since \(w'(X)=w(X)\) in this case, we obtain
\[
    \alpha^2w'(X)^2
    =w(X)^2+(\alpha^2-1)w(X)^2
    \le M_-+(\alpha^2-1)M_+.
\]
Taking the maximum over both clusters of every pair in
\(\mathcal W_-\) proves \eqref{eq:sq}.

\emph{Combining the two cases.}
We apply \eqref{eq:prod}, then the induction hypothesis with weights
\(w'\) in the closed configuration and \(w\) in the open configuration,
and finally \eqref{eq:sq}. Since \(1-(1-p)\alpha\ge0\), we obtain
\begin{align*}
    \EE J
    &=(1-p)\EE J_-+p\,\EE J_+\\
    &\le (1-p)\alpha\,\EE J'_-
        +\bigl(1-(1-p)\alpha\bigr)\EE J_+\\
    &\le \PP(V)^{1/3}
        \bigl[(1-p)\alpha^2\EE M'_-
        +\bigl(1-(1-p)\alpha\bigr)\beta\,\EE M_+\bigr]\\
    &\le \PP(V)^{1/3}
        \bigl[(1-p)\EE M_-+
        \{(1-p)(\alpha^2-1)
        +\bigl(1-(1-p)\alpha\bigr)\beta\}\EE M_+\bigr].
\end{align*}
It remains to show that the coefficient in braces is at most \(p\).
Subtracting it from \(p\) and using
\((1-p)(\alpha^3-\beta^3)=1-\beta^3\), we find
\[
    1-\beta-(1-p)\alpha(\alpha-\beta)
    =\frac{(1-\beta)(\alpha-1)(\alpha-\beta^2)}
           {\alpha^2+\alpha\beta+\beta^2}
    \ge0.
\]
Consequently,
\[
    \EE J
    \le \PP(V)^{1/3}
       \bigl[(1-p)\EE M_-+p\,\EE M_+\bigr]
    =\PP(V)^{1/3}\EE M.
\]
This completes the induction.

\section{Proof of the one-box lemma}\label{sec:local}

We adapt the cluster exploration argument of Aizenman, Kesten and
Newman~\citep{AKN} and Hutchcroft~\citep{H}. See also Cerf~\citep{Cerf}
for a related two-arm estimate in site percolation.
Let \(B_1,\ldots,B_m\) be a tiling of the torus by translates of \(B\).
Write \(F_i\) for
the event that all edges with both endpoints in \(B_i\) are open.
We may assume that \(p_B=\PP(F_i)>0\), since otherwise
\eqref{eq:local} is immediate.

\emph{Merging clusters.}
Give each open cluster \(X\) weight \(f(|X|)\), where
\(f(k)=\min\{k/n,1\}\), and let
\[
    U_i=\sum_{X:\,X\cap B_i\ne\varnothing} f(|X|).
\]
Opening all internal edges of \(B_i\) merges the clusters meeting
\(B_i\) into a single cluster. By subadditivity of \(f\), this
operation cannot increase \(U_i\). On \(D(B_i,B_i)\), it reduces
\(U_i\) from at least two to exactly one.

By independence, the resulting configuration has the law of
percolation conditioned on \(F_i\). Put \(\xi_i=p_B-\ind_{F_i}\).
By translation invariance,
\begin{align*}
    p_B\,h(B,B)
    &\le p_B\bigl(\EE U_i-\EE[U_i\mid F_i]\bigr)\\
    &=p_B\EE U_i-\EE[U_i\ind_{F_i}]
     =\EE[\xi_i U_i].
\end{align*}
For each cluster \(X\), put
\(Z(X)=\sum_{i:\,B_i\cap X\ne\varnothing}\xi_i\).
Summing over the tiles gives
\begin{equation}\label{eq:share}
    mp_B\,h(B,B)
    \le \EE\sum_X f(|X|)Z(X) = \EE \sum_v\frac{Z(C(v))}{\max\{n,|C(v)|\}}.
\end{equation}
Since the open clusters partition the vertex set, we may
distribute the contribution of each cluster equally among
its vertices. Using \(f(k)/k=1/\max\{n,k\}\), we obtain
\[
    \sum_X f(|X|)Z(X)
    =\sum_X\sum_{v\in X}
        \frac{f(|X|)}{|X|}Z(X)
    =\sum_v\frac{Z(C(v))}{\max\{n,|C(v)|\}}.
\]

\emph{Exploring a cluster.}
Fix a vertex \(v\). First reveal the states of all edges whose
endpoints belong to different tiles. Then reveal all internal
edges of the tile containing \(v\).

At each subsequent step, consider the set of vertices connected
to \(v\) by open edges revealed so far. If this set intersects
an unexamined tile, choose the first such tile in a fixed
ordering and reveal all its internal edges. Stop when no such
tile remains.

Every examined tile meets \(C(v)\). Conversely, suppose that at
termination some unexamined tile meets \(C(v)\). Follow an open path
from \(v\) to that tile, and let \(x\) be the first vertex on the path
in any unexamined tile. Each edge of the path up to \(x\) either
joins different tiles or lies inside an examined tile. Thus \(x\)
is connected to \(v\) by revealed open edges.
Since the tile containing \(x\) is still unexamined, the
exploration could not have stopped, contradicting the
stopping rule. Thus we examine exactly the tiles meeting
\(C(v)\). Since they are disjoint, their number \(T\) is at most
\(|C(v)|\).

\emph{The second-moment bound.}
Let \(S_t\) be the sum of the first \(t\wedge T\) revealed values of
\(\xi_i\), and let \(\mathcal F_t\) record all edges revealed by then,
including those between tiles. Thus \(S_0=0\) and \(S_m=Z(C(v))\).
To account for the random number of tiles examined, put
\[
    R_t=\frac{S_t^2}{(n+(t\wedge T))^2},\qquad 0\le t\le m.
\]
On \(\{t<T\}\), the choice of the next tile is \(\mathcal F_t\)-measurable.
Its internal edges still have their original product law conditional
on \(\mathcal F_t\). Hence \(S_{t+1}-S_t\) has conditional mean zero
and conditional variance \(p_B (1-p_B)\), so
\[
    \EE[R_{t+1}\mid\mathcal F_t]
    \le \frac{S_t^2+1}{(n+t+1)^2}
    \le R_t+\frac{1}{(n+t+1)^2}.
\]
On \(\{t\ge T\}\), we have \(R_{t+1}=R_t\). Thus
\(\EE[R_{t+1}\mid\mathcal F_t]\le R_t+(n+t+1)^{-2}\) for every
\(0\le t<m\).
Taking expectations and summing over \(0\le t<m\) gives
\[
    \EE\!\left[\frac{Z(C(v))^2}{(n+T)^2}\right]=\EE R_m
    \le \sum_{k=n+1}^{n+m}\frac{1}{k^2}\le\frac1n.
\]
Since \(n+T\le2\max\{n,|C(v)|\}\), the Cauchy--Schwarz inequality gives
\[
    \EE\!\left[\frac{|Z(C(v))|}{\max\{n,|C(v)|\}}\right]
    \le 2\EE\!\left[\frac{|Z(C(v))|}{n+T}\right]
    \le \frac{2}{\sqrt n}.
\]
There are \(m|B|\) vertices, so \eqref{eq:share} yields
\(m p_B \,h(B,B)\le 2m|B|/\sqrt n\). Dividing by \(m\) proves
\eqref{eq:local}.

\paragraph*{Acknowledgments.}
 The work of W.W. is supported in part by a MOST grant and by the NYUSH-Boost Fund.  S.Y. is supported by CNPq Universal
Grant 401314/2025-1, CNPq grant 408590/2024-6 and FAPESP grant 2025/27064-6. 

\paragraph*{Statement of AI usage}
We benefited from the assistance of AI tools in our study. We directed ChatGPT-6.3 Astra to find a proof of Lemma \ref{lem:middle} under our direction, which leads to a new proof of the finite size criterion.  The authors subsequently heavily revised and rewrote the draft.

\end{document}